\documentclass{amsart} 

\usepackage{amsmath,amssymb,amsthm} 
\usepackage{capt-of}
\usepackage{graphicx} 
\usepackage{enumerate}
\usepackage{booktabs}
\usepackage{color}
\usepackage{tikz-cd}
\usepackage[hmargin=1.2in,vmargin=1in,includehead]{geometry}
\usepackage{hyperref} 

\newcommand{\qua}{\hskip 0.4em \ignorespaces}
\def\arxiv#1{\relax\ifhmode\unskip\qua\fi
\href{https://arxiv.org/abs/#1}%
{\tt arXiv:\penalty -100\unskip#1}}

\def\MR#1{\relax\ifhmode\unskip\qua\fi
\href{https://mathscinet.ams.org/mathscinet-getitem?mr=#1}{\tt MR#1}}
\def\ZB#1{\relax\ifhmode\unskip\qua\fi
\href{https://zbmath.org/?q=an:#1}{\tt Zbl\:#1}}
\def\xox#1{\csname xx#1\endcsname}

\renewenvironment{thebibliography}[1]{
  \begin{oldthebibliography}{ABC12}\small
    \setlength{\itemsep}{.5ex}
    \setlength{\parskip}{0em}
}
{
  \end{oldthebibliography}
}

\newcommand{\Z}{\mathbb{Z}}

\newcommand{\Kh}{\operatorname{Kh}}
\newcommand{\im}{\operatorname{im}}

\newtheoremstyle{thm}{}{}{\itshape}{}{\bfseries}{}{ }{} 
\newtheoremstyle{definition}{}{}{}{}{\bfseries}{}{ }{} 

\theoremstyle{thm}
\newtheorem{Theorem}{Theorem}[section]
\newtheorem{theorem}[Theorem]{Theorem}
\newtheorem{lem}[Theorem]{Lemma}
\newtheorem{proposition}[Theorem]{Proposition}

\theoremstyle{definition}

\newtheorem{rem}[Theorem]{Remark}

\definecolor{amaranth}{rgb}{0.9, 0.17, 0.31} 
\definecolor{carrotorange}{rgb}{0.93, 0.57, 0.13} 
\definecolor{citrine}{rgb}{0.89, 0.82, 0.04} 
\definecolor{dartmouthgreen}{rgb}{0.05, 0.5, 0.06} 
\definecolor{ballblue}{rgb}{0.13, 0.67, 0.8} 
\definecolor{ceruleanblue}{rgb}{0.16, 0.32, 0.75} 
\definecolor{amethyst}{rgb}{0.6, 0.4, 0.8} 
\definecolor{amber}{rgb}{1.0, 0.75, 0.0} 
\definecolor{burlywood}{rgb}{0.87, 0.72, 0.53} 

\numberwithin{equation}{section}

\begin{document}

\title{Every torsion appears in Khovanov homology}

\author{Marc Kegel}
\address{Universidad de Sevilla, Dpto.\ de Álgebra, Avda.\ Reina Mercedes s/n, 41012 Sevilla, Spain}
\email{kegelmarc87@gmail.com}

\date{\today}

\begin{abstract}
For every finitely presented abelian group $G$ and every pair of integers $(h,q)$, we construct a link whose integral Khovanov homology in bidegree $(h,q)$ contains $G$ as a direct summand. In particular, this shows that any abelian torsion group appears as a subgroup in Khovanov homology.
\end{abstract}


\makeatletter
\@namedef{subjclassname@2020}{%
 \textup{2020} Mathematics Subject Classification}
\makeatother


\maketitle

\section{Introduction}

In this article, we demonstrate the appearance of every finite abelian torsion group in integral Khovanov homology. Przytycki--Sazdanovi\'c~\cite[p.~278]{PS} discussed the possibility of arbitrary torsion in Khovanov homology. Sazdanovi\'c~\cite[p.~129]{Saz} proposed constructing links with torsion of prescribed order, and Mukherjee~\cite[Project~6.10]{MukTh} explicitly asked whether every finite abelian group occurs as torsion for some link. Mukherjee and Sch\"utz~\cite{MS} realized every power of $3$, $5$ and $7$. Mukherjee, Przytycki, Silvero, Wang and Yang~\cite{MPSWY} found cyclic summands of order $2^e$ for $1\le e\le23$. Recently, Liu and Liu~\cite[Theorem~1.2]{LL} realized every power of $2$ as the order of a cyclic direct summand in both reduced and unreduced integral Khovanov homology of knots of braid index four. In odd Khovanov homology, Ebert and Schelstraete~\cite[Corollary~1.4]{ES} realized every torsion order using certain pretzel links. For (even) Khovanov homology, we prove the following.

\begin{theorem}\label{thm:main}
For every finitely presented abelian group $G$ and every pair of integers $(h,q)$ there is an oriented link $L_{G,(h,q)}$ in $S^3$ such that $G$ is a direct summand of $\Kh^{h,q}(L_{G,(h,q)};\Z)$.
\end{theorem}

\begin{figure}[htb]
	\centering
	\includegraphics[width=.65\linewidth]{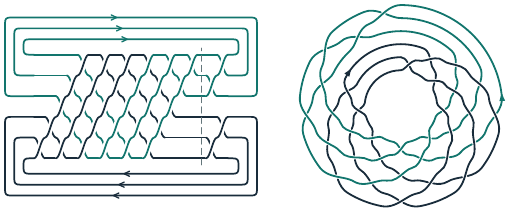}
	\par\smallskip
	$\beta_3=[-1,-2,-3,-4,-5]^6 *[-1,-2,-4,-5]$
	\caption{Two diagrams of the oriented link $B_3$. In the horizontal braid, the full-twist lies to the left of the dashed line. KnotJob~\cite{KnotJob} gives $\Kh^{0,0}(B_3)=\Z\oplus\Z_3$.}
	\label{fig:braid}
\end{figure}

For realizing torsion, we define for $n\ge2$, the link $B_n$ as the closure of the $2n$-braid
\begin{align*}
 \beta_n=\big[-1,-2,\ldots,-(2n-1)\big]^{2n} * \big[ -1,\ldots,-(n-1),-(n+1),\ldots,-(2n-1)\big],
\end{align*}
where we oriented the components as shown in Figure~\ref{fig:braid}.

\begin{theorem}\label{thm:odd}
For every odd integer $n\geq3$, the group $\Kh^{0,0}(B_n;\Z)$ contains $\Z_n$ as a direct summand.
\end{theorem}

\begin{rem}\label{rem:even}
Proposition~\ref{prop:torsion-class} constructs an element of order $n$ in $\Kh^{0,0}(B_n;\Z)$ for every $n\geq2$. This element always generates a direct summand, as discussed in~\cite{data}. However, here we only give the easier argument for odd $n$, since this is sufficient for proving Theorem~\ref{thm:main}. 
\end{rem}

Our proof of Theorem~\ref{thm:odd} is independent of the previously mentioned results on the realization of torsion. Starting from the computations of Manolescu--Neithalath~\cite{MN} and Ren~\cite{Ren} for full-twist torus links, we give an elementary argument based on Viro's long exact sequence and saddle maps to realize torsion. 

A related result in knot Floer homology was recently obtained by Cheng, Li, and Wang~\cite[Theorem~1.2]{CLW}. They proved that for every $n\geq 2$ there is a knot $K$ in $S^3$ such that $\Z_n$ is a direct summand of $\widehat{\mathrm{HFK}}(K;\Z)$. 

\subsection*{Conventions}
We use unreduced Khovanov homology~\cite{Kh}, with homological grading $h$, quantum grading $q$, and coefficient group $\Z$, which we omit from the notation. The unknot has generators $1$ and $x$ in bidegrees $(0,1)$ and $(0,-1)$, respectively. For a diagram with $c_+$ positive and $c_-$ negative crossings, the normalization shifts the unnormalized complex by $(-c_-,c_+-2c_-)$. We write $\overline{L}$ for the oriented mirror of an oriented link $L$.

\subsection*{Acknowledgements and AI use}
I thank Isacco Nonino for his inspiring talk \emph{Khovanov monodromy groups via motions} about his preprint~\cite{CFNT} at the IMUS Mar\'ia de Maeztu Seminar in Sevilla on November 20, 2026. The idea for this construction arose during his talk. Using this idea, a first draft of this article was created the next day by ChatGPT 6.2 Astra. The preliminary five-page version is available in~\cite{data}. I have extensively changed, extended, and (hopefully) improved the argument and the exposition. All figures and diagrams were created by ChatGPT 6.2 Astra. 

Parts of the arguments were discovered and verified using SnapPy~\cite{SnapPy} and KnotJob~\cite{KnotJob}. These computations can be accessed at~\cite{data}.

I am also grateful to Marco Golla, Alexis Gu\'erin, Lukas Lewark, Marco Marengon, Laura Marino, Louis-Hadrien Robert, Andr\'as Stipsicz, Emmanuel Wagner, and Chen Zhang, the organizers and participants of the \emph{Lasagna Eating Group} in the first half of 2025 and the subsequent \emph{Focused Workshop on Khovanov Homology and Exotic Manifolds}, held at the Erd\H{o}s Center in Budapest from June~30 to July~4, 2025. It was through these events that I learned about the work of Manolescu--Neithalath~\cite{MN} and Ren~\cite{Ren} on the Khovanov homology of full-twist torus links. Their computations turned out to be a key ingredient in the present article.

Isacco's visit to Sevilla was sponsored by the IMUS and the IMUS-Maria de Maeztu grant CEX2024-001517-M - Apoyo a Unidades de Excelencia María de Maeztu, funded by MICIU/AEI/10.13\-039/5011\-00011033. I acknowledge that this article would not exist without Isacco's talk, his funded visit, and ChatGPT.

\subsection*{Grant support}
The author is supported by a Ram\'on y Cajal grant (RYC2023-043251-I) and by the project PID2024-157173NB-I00 funded by MCIN/AEI/10.13\-039/501100011033, ESF+ and FEDER, EU, and by the VII Plan Propio de Investigaci\'on y Transferencia (SOL2025-36103) of the University of Sevilla.


\section{Background}\label{sec:background}

In this section, we describe some of the standard background material that will be needed in the proof of the theorems.

\subsection{Viro's long exact sequence}\label{sec:skein}
\begin{figure}[htb]
\centering
\includegraphics[width=.66\linewidth]{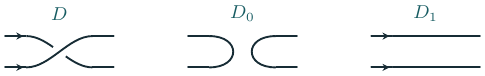}
\caption{A negative crossing and its two resolutions. The straight resolution $D_1$ inherits the strand orientations.}
\label{fig:local}
\end{figure}

Let $D_0,D_1$ be the two resolutions of a negative crossing $c$ in an oriented diagram $D$. Figure~\ref{fig:local} shows the negative crossing used below. We give the oriented resolution $D_1$ its induced orientation. On the other resolution $D_0$ we choose an orientation agreeing with $D$ on the components disjoint from the crossing. Write $w=w(D)$ and $w_i=w(D_i)$ for their writhes.

\begin{lem}[Viro~\cite{Viro}]\label{lem:negative}\pushQED{\qed}
If the crossing $c$ is negative we define $\alpha=(w_0-w+1)/2$. Then there exists a long exact sequence of the form
\begin{equation*}
 \cdots \to \Kh^{h,q+1}(D_1) \to \Kh^{h,q}(D) \to \Kh^{h+\alpha,q+3\alpha-1}(D_0) \xrightarrow{\partial} \Kh^{h+1,q+1}(D_1) \to \cdots . \qedhere
\end{equation*}\popQED
\end{lem}

The connecting map $\partial$ is induced by the saddle from $D_0$ to $D_1$, up to sign. Reorienting components changes the gradings by $(\Delta w/2,3\Delta w/2)$, where $\Delta w$ is the new writhe minus the old one.

\subsection{Mirrors and split unions}
Here we briefly recall how to compute the Khovanov homology groups of mirrors and disjoint unions.

\begin{lem}[{Khovanov \cite[Section~7.3]{Kh}}]\label{lem:mirror}\pushQED{\qed}
There is a split short exact sequence
\begin{equation*}
 0 \to \operatorname{Ext}\big(\Kh^{1-h,-q}(L),\Z\big) \to \Kh^{h,q}(\overline L) \to \operatorname{Hom}\big(\Kh^{-h,-q}(L),\Z\big) \to 0 . \qedhere
\end{equation*}\popQED
\end{lem}

\begin{lem}[Khovanov  {\cite[Proposition~33]{Kh}}]\label{lem:kunneth}\pushQED{\qed}
There is a split short exact sequence
\begin{equation*}
 0 \to \bigoplus_{\substack{i+i'=h\\j+j'=q}}\Kh^{i,j}(L)\otimes\Kh^{i',j'}(L') \to \Kh^{h,q}(L\sqcup L') \to \bigoplus_{\substack{i+i'=h+1\\j+j'=q}} \operatorname{Tor}\big(\Kh^{i,j}(L),\Kh^{i',j'}(L')\big) \to 0 . \qedhere
\end{equation*}\popQED
\end{lem}

\subsection{Moving torsion in bidegree \texorpdfstring{$(0,0)$}{(0,0)}} 

Next, we explain a trick to move torsion of one link into bidegree $(0,0)$ of another link.

\begin{lem}\label{lem:doublemirror}
	If $\Z_m$ is a direct summand of $\Kh^{h,q}(L)$, then $\Z\oplus\Z_m$ is a direct summand of $\Kh^{0,0}(L\sqcup\overline L)$.
\end{lem}

\begin{proof}
	By Lemma~\ref{lem:mirror}, $\Kh^{1-h,-q}(\overline L)$ contains $ \operatorname{Ext}(\Z_m,\Z)=\Z_m$ as a direct summand, since the $\operatorname{Hom}$ term is free. The two bidegrees $(h,q)$ and $(1-h,-q)$ contribute $\operatorname{Tor}(\Z_m,\Z_m)=\Z_m$ to the split K\"unneth sequence of Lemma~\ref{lem:kunneth} in bidegree $(0,0)$.
	
	The Jones polynomial is nonzero at $1$, so some $\Kh^{i,j}(L)$ has a free summand. By Lemma~\ref{lem:mirror} its dual gives a free summand in $\Kh^{-i,-j}(\overline L)$. Their tensor product supplies the desired copy of $\Z$ in the same K\"unneth sequence.
\end{proof}

\subsection{The Khovanov homology of a full-twist torus link}\label{sec:twist} 
For the proof of Theorem~\ref{thm:odd}, we will need the computations of parts of the Khovanov homology of full-twist torus links due to Manolescu--Neithalath~\cite{MN} and Ren~\cite{Ren}. We write $F_m=[-1,-2,\ldots,-(m-1)]^m$ for an $m$-stranded full-twist braid. Let $K_a$ be the closure of $F_{2a}$ with its strands oriented alternatingly. Note that as an unoriented link $K_a$ is the $(2a,-2a)$-torus link. We write $U_b$ for the $b$-component unlink. At an arc of $K_a$ just after the full-twist, let $m_i$ denote the map on Khovanov homology induced by merging a small split unknot $U_1$ with strand $i$. 

\begin{lem}[{Manolescu--Neithalath \cite[Theorem~6.3, Proposition~6.4 and~(32)]{MN}}]\label{lem:center}\pushQED{\qed}
For $a\ge1$, we have the following Khovanov homology groups of $K_a$
\begin{align*}
    \Kh^{0,q}(K_a)&\cong0 \,\textrm{ for } q>2a,\\
    \Kh^{0,2a}(K_a)&\cong\Z, \\
    \Kh^{0,2a-2}(K_a)&\cong\Z^{2a-1}.
\end{align*}
Moreover, for a generator $u_a$ of $\Kh^{0,2a}(K_a)$, we define the \emph{strand class} of the $i$-th strand by
\begin{equation*}
 X_i=(-1)^i m_i(u_a\otimes x).
\end{equation*}
Then
\begin{equation*}
 \Kh^{0,2a-2}(K_a)=\langle X_1,\ldots,X_{2a}\mid X_1+\cdots+X_{2a}=0\rangle. \qedhere
\end{equation*}\popQED
\end{lem}

\filbreak
\begin{lem}[{Ren~\cite[Theorem~2.1 and Corollary~2.2]{Ren}}]\label{lem:range}
For $a\ge1$ and $h\ge1$, we have the following Khovanov homology groups of $K_a$
\begin{alignat*}{2}
 \Kh^{h,q}(K_a)&=0 &&\qquad\text{for }q>2a+2h,\\
 \Kh^{h,2a+2h}(K_a)&=0 &&\qquad\text{for }h\ne2,\\
 \Kh^{2,2a+4}(K_a)&\cong\Z.
\end{alignat*}
Furthermore, $\Kh^{h,q}(K_a)$ is free abelian for $q\ge2a+2h-2$. Moreover, for $a\ge2$, the saddle cobordism joining two adjacent strands of $K_a$ induces isomorphisms
\begin{equation*}
\begin{aligned}
 \Kh^{0,2a}(K_a)&\xrightarrow{\ \cong\ }\Kh^{0,2a-1}(K_{a-1}\sqcup U_1)\\
 u_a&\longmapsto\pm u_{a-1}\otimes 1\\
 \Kh^{2,2a+4}(K_a)&\xrightarrow{\ \cong\ }\Kh^{2,2a+3}(K_{a-1}\sqcup U_1)\\
 v_a&\longmapsto\pm v_{a-1}\otimes 1
\end{aligned}
\end{equation*}
where $u_a$ is as in Lemma~\ref{lem:center} and $v_a$ denotes a generator of $\Kh^{2,2a+4}(K_a)$.
\end{lem}

\begin{proof}
The mirror $\overline{K_a}$ is obtained from the positive torus link $T(2a,2a)$ by reversing the orientations of $a$ components, which shifts the bigrading by $(-2a^2,-6a^2)$. Thus, by~\cite[Theorem~2.1(i)]{Ren}, the group $\Kh^{-h,-q}(\overline{K_a})$ vanishes unless $0\le h\le 2a^2$ and
\begin{equation*}
 q\le 2a+2\left\lfloor\frac{h}{2}\right\rfloor
 +2\left\lfloor\sqrt{\frac{h}{2}}\right\rfloor
 \le 2a+2h.
\end{equation*}
Equality in the second inequality holds precisely for $h=0,2$. In both cases, the group at $q=2a+2h$ is infinite cyclic by~\cite[Corollary~2.2]{Ren}. In particular, for $q\ge 2a+2h-2$, the group $\Kh^{1-h,-q}(\overline{K_a})$ is either trivial or infinite cyclic. Hence the $\operatorname{Ext}$ term in Lemma~\ref{lem:mirror} vanishes and we obtain
\begin{equation*}
 \Kh^{h,q}(K_a)\cong\operatorname{Hom}\big(\Kh^{-h,-q}(\overline{K_a}),\Z\big).
\end{equation*}
This proves the assertions about the Khovanov homology groups.

Finally, applying~\cite[Theorem~2.1(i)]{Ren} with $(p,q)=(a,a)$ and $(a+1,a-1)$, respectively, yields, after reorienting, the saddle isomorphisms
\begin{equation*}
 \Kh^{-h,-2a-2h+1}(\overline{K_{a-1}}\sqcup U_1)
 \xrightarrow{\ \cong\ }
 \Kh^{-h,-2a-2h}(\overline{K_a})
\end{equation*}
for $h=0,2$. By Lemma~\ref{lem:kunneth} and the above argument, the corresponding $\operatorname{Ext}$ terms vanish on both sides. Mirroring and reversing the saddle dualizes these isomorphisms. Since only the label $1$ on the split unknot contributes in the resulting target groups, the claim follows.
\end{proof}


\section{Constructing torsion}\label{sec:braid}
In this section, we prove Theorem~\ref{thm:odd}. We start with the full-twist torus link $K_n$ and obtain $B_n$ by adding the extra crossings. Using Viro's long exact sequence, we show that the image of $X_1+X_{n+1}$ in $\Kh^{0,0}(B_n)$ has order exactly $n$ for every $n\geq2$.

\subsection{Notation}
\newcommand{\khword}[1]{\text{\normalfont\ttfamily #1}}
We start by fixing the notation that we want to use in this section.
\subsubsection{Braids}
As usual, we draw braids from left to right and label their strands from bottom to top. For $e>0$, we denote a positive or negative crossing between strands $e$ and $e+1$ by $e$ or $-e$, respectively, as illustrated in Figure~\ref{fig:braid}.

\subsubsection{Resolutions}
\begin{figure}[htbp]
\centering
\includegraphics[width=.56\linewidth]{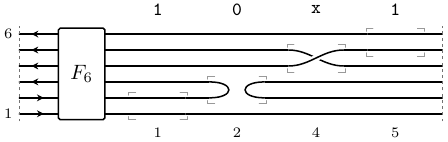}
\caption{The diagram $\khword{10x1}$, where the letters above the four slots correspond to the braid positions below them. }
\label{fig:exB3}
\end{figure}

We consider the braid
\begin{align*}
 \beta_n=\big[-1,-2,\ldots,-(2n-1)\big]^{2n} * \big[ -1,\ldots,-(n-1),-(n+1),\ldots,-(2n-1)\big].
\end{align*}
Throughout this section, we only resolve the last $2n-2$ crossings of $\beta_n$, i.e. those following the full-twist. We index these crossings by their braid positions
\begin{equation*}
 1,\ldots,n-1,n+1,\ldots,2n-1.
\end{equation*}
A word of length $2n-2$ in the symbols $\khword{0},\khword{1},\khword{x}$ determines a link diagram as follows. A $\khword{0}$ indicates the \emph{turnback resolution} $D_0$, a $\khword{1}$ the \emph{straight resolution} $D_1$, and an $\khword{x}$ leaves the corresponding crossing unchanged (see Figure~\ref{fig:local}). We then take the braid closure of the resulting tangle. Figure~\ref{fig:exB3} illustrates the partial resolution $\khword{10x1}$. We call a resolution \emph{complete} if its word contains no $\khword{x}$.

\subsubsection{Saddle maps}\label{sec:saddle-maps}
Let $D$ be a diagram with an unresolved crossing at braid position $e$. We denote its two resolutions by $D_0$ and $D_1$. Suppressing the gradings, we write the relevant part of the long exact sequence of Lemma~\ref{lem:negative} as
\begin{equation*}
 \cdots\longrightarrow\Kh(D_0)\xrightarrow{\partial_e}\Kh(D_1)\xrightarrow{i_e}\Kh(D)\longrightarrow\cdots.
\end{equation*}
Here, $i_e$ is induced by the inclusion of the subcomplex consisting of states that are straight at $e$. We refer to passing from $D_1$ to $D$ as \emph{restoring} the crossing at position $e$. The connecting homomorphism $\partial_e$ is induced, up to sign, by the saddle cobordism from $D_0$ to $D_1$.

If $D_0$ and $D_1$ are complete resolutions, we denote the map induced by this saddle by $f_e$ and the map induced by the reverse saddle by $g_e$.

\subsection{The case \texorpdfstring{$n=3$}{n=3}}\label{sec:case-three}

To illustrate the main idea of the proof of Theorem~\ref{thm:odd}, we first construct an element of order three in $\Kh^{0,0}(B_3)$.

\begin{figure}[htbp]
\centering
\includegraphics[width=.98\linewidth]{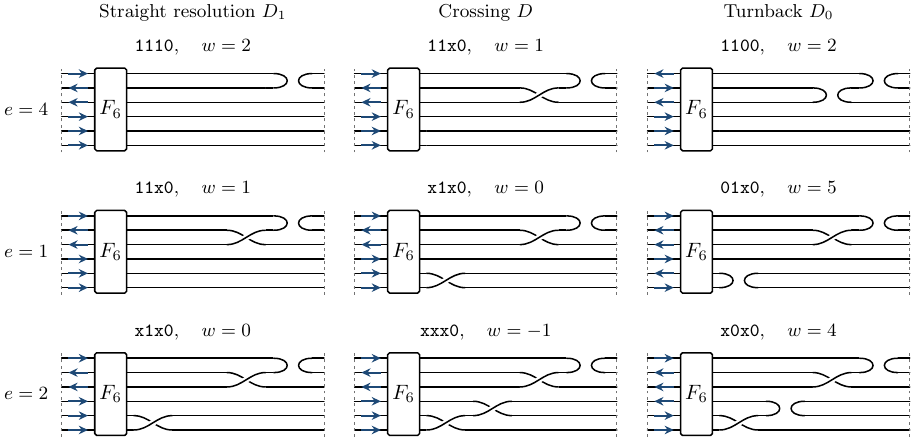}
\caption{The three skein triples, their link types, and their writhes.}
\label{fig:0-res}
\end{figure}

\begin{figure}[htbp]
\centering
\includegraphics[width=.90\linewidth]{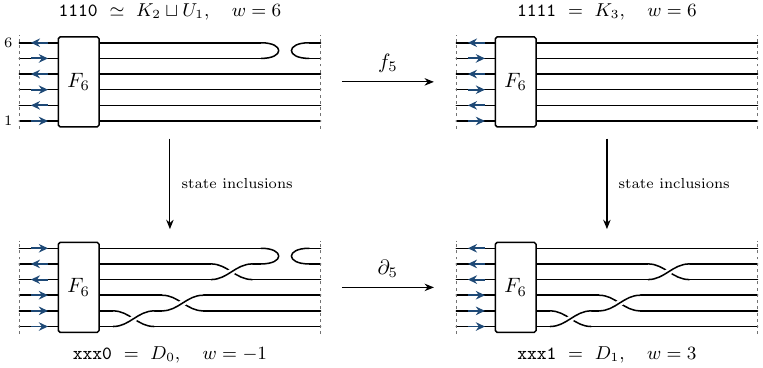}
\caption{For the last crossing in the diagram $\khword{xxxx}=B_3$, we get $D_0=\khword{xxx0}$ and $D_1=\khword{xxx1}$. Straightening the first three positions gives the two diagrams in the top row. The saddle across the top is $f_5$. Across the bottom, it is $\partial_5$.}
\label{fig:last-saddle}
\end{figure}

In the proof, we will need to consider the eight diagrams given by $\khword{xxxx}$, $\khword{xxx0}$, $\khword{xxx1}$, $\khword{x0x0}$, $\khword{01x0}$, $\khword{1100}$, $\khword{1110}$, and $\khword{1111}$. The diagram of $\khword{xxxx}=B_3$ is shown in Figure~\ref{fig:braid}. Figures~\ref{fig:0-res} and~\ref{fig:last-saddle} show its resolutions and the intermediate diagrams $\khword{11x0}$ and $\khword{x1x0}$. From these diagrams one can read off their link types and writhes as shown in Table~\ref{tab:b3-writhes}.

\begin{table}[htbp]
\centering
\caption{Link types and writhes for $B_3$ and its indicated resolutions.}
\label{tab:b3-writhes}
\renewcommand{\arraystretch}{1.15}
\begin{tabular}{@{}l@{\qquad}l@{}}
\toprule
Link type & Writhe \\
\midrule
$\khword{xxxx} = B_3$                                  & $w(\khword{xxxx}) = 2$  \\
$\khword{xxx0} = D_0 \simeq {F_4 * [-1,-2]}$    & $w(\khword{xxx0}) = -1$ \\
$\khword{xxx1} = D_1 \simeq {F_6 * [-1,-2,-4]}$      & $w(\khword{xxx1}) = 3$  \\
\addlinespace
$\khword{x0x0} \simeq K_1$                             & $w(\khword{x0x0}) = 4$  \\
$\khword{01x0} \simeq K_1 \sqcup U_1$                  & $w(\khword{01x0}) = 5$  \\
\addlinespace
$\khword{1100} \simeq K_2$                             & $w(\khword{1100}) = 2$  \\
$\khword{1110} \simeq K_2 \sqcup U_1$                  & $w(\khword{1110}) = 2$  \\
$\khword{1111} = K_3$                                  & $w(\khword{1111}) = 6$  \\
\bottomrule
\end{tabular}
\end{table}

For the complete resolutions $\khword{1100}$ and $\khword{1110}$, we choose alternating orientations, as illustrated for $\khword{1110}$ in Figure~\ref{fig:last-saddle}. This changes their writhes from $2$ to $6$ and shifts their bigradings by $(2,6)$, as explained in Section~\ref{sec:skein}.

Thus, by Lemma~\ref{lem:negative}, these groups fit into the following four exact sequences.
\begin{align*}
 \underbrace{\Kh^{0,6}(\khword{1100})}_{\cong 0} &\longrightarrow \underbrace{\Kh^{0,5}(\khword{1110})}_{\cong \Z} \xrightarrow{i_4} \Kh^{-2,-2}(\khword{11x0}) \longrightarrow \underbrace{\Kh^{1,6}(\khword{1100})}_{\cong 0},\\
 \underbrace{\Kh^{0,5}(\khword{01x0})}_{\cong 0} &\longrightarrow \Kh^{-2,-2}(\khword{11x0}) \xrightarrow{i_1} \Kh^{-2,-3}(\khword{x1x0}) \longrightarrow \underbrace{\Kh^{1,5}(\khword{01x0})}_{\cong 0},\\
 \underbrace{\Kh^{0,4}(\khword{x0x0})}_{\cong 0} &\longrightarrow \Kh^{-2,-3}(\khword{x1x0}) \xrightarrow{i_2} \Kh^{-2,-4}(\khword{xxx0}) \longrightarrow \underbrace{\Kh^{1,4}(\khword{x0x0})}_{\cong 0},\\
 \underbrace{\Kh^{-2,-4}(\khword{xxx0})}_{\cong \Z} &\xrightarrow{\partial_5 } \Kh^{0,1}(\khword{xxx1})\xrightarrow{i_5}\Kh^{0,0}(B_3) \longrightarrow\Kh^{-1,-4}(\khword{xxx0}).
\end{align*}

The groups at the left and right of the first three sequences are trivial by Lemmas~\ref{lem:center}, \ref{lem:range}, and~\ref{lem:kunneth}. Thus, the maps $i_4$, $i_1$, and $i_2$ (induced by the state inclusions on the chain level) in the first three sequences are isomorphisms. Again by Lemma~\ref{lem:center} and~\ref{lem:kunneth} we get that $\Kh^{0,5}(\khword{1110})\cong \Z$ generated by $u_2\otimes 1$. We denote the image of this generator in $\Kh^{-2,-4}(\khword{xxx0})\cong\Z$ by $1$.

Next, we argue that the saddle $f_5$ shown in Figure~\ref{fig:last-saddle} acts as follows
\begin{align*}
f_5\colon\Z\cong\Kh^{0,5}(\khword{1110})&\longrightarrow\Kh^{0,4}(\khword{1111})=\langle X_1,\ldots,X_6\,\vert\, X_1+\cdots+X_6=0\rangle  \\
u_2\otimes 1&\longmapsto \pm (X_6-X_5).
\end{align*}

By Lemma~\ref{lem:range}, the reverse saddle $g_5$ sends $u_3$ to $\pm u_2\otimes 1$. The composition $f_5\circ g_5$ forms a tube between strands $5$ and $6$. Thus, by the neck-cutting relation~\cite[Section~11.2]{BN} and the definition of the strand classes in Lemma~\ref{lem:center}, we obtain
\begin{align*}
 f_5(u_2\otimes 1)&=\pm f_5g_5(u_3)\\
 &=\pm\bigl(m_5(u_3\otimes x)+m_6(u_3\otimes x)\bigr)\\
 &=\pm(X_6-X_5).
\end{align*}

By naturality, $\partial_5$ sends the transported generator of $\Kh^{-2,-4}(\khword{xxx0})$ to the image of $\pm(X_6-X_5)$ in $\Kh^{0,1}(\khword{xxx1})$. Let
\begin{align*}
 i\colon \Kh^{0,4}(\khword{1111})\longrightarrow\Kh^{0,1}(\khword{xxx1})
\end{align*}
denote the composition of the state inclusion maps on the right of Figure~\ref{fig:last-saddle}. Restoring the crossings at positions $1,2,4$ imposes precisely the relations
\begin{align*}
 i(X_1)=i(X_2)=i(X_3),\qquad i(X_4)=i(X_5),
\end{align*}
as we will show in Lemma~\ref{lem:one-relation} in the general case. Writing $A=i(X_1)$ and $B=i(X_4)$, we therefore obtain
\begin{align*}
 \im(i)&=\langle A,B,i(X_6)\mid 3A+2B+i(X_6)=0\rangle\\
 &\cong\Z\langle A\rangle\oplus\Z\langle B\rangle.
\end{align*}
With compatible choices of signs, we obtain the following commutative diagram.

\begin{center}
\begin{tikzpicture}[
  group/.style={text=blue!48!black},
  element/.style={text=red!68!black},
  map/.style={draw=blue!48!black, line width=.6pt,
              -{Straight Barb[length=4.5pt,width=6pt]}},
  element map/.style={draw=red!68!black, line width=.6pt,
              {Bar[width=6pt]}-{Straight Barb[length=4.5pt,width=6pt]}},
  every node/.style={inner sep=2pt}
]
\node[group] (TL) at (2,4.75) {$\mathbb{Z}\cong\Kh^{0,5}(\khword{1110})$};
\node[group] (TR) at (8.9,4.75) {$\Kh^{0,4}(\khword{1111})$};
\node[group] (BL) at (2,0) {$\Kh^{-2,-4}(\khword{xxx0})$};
\node[group] (BR) at (8.9,0) {$\Kh^{0,1}(\khword{xxx1})$};
\node[group,anchor=west] at (TR.east)
  {$=\langle X_1,\ldots,X_6 \mid X_1+\cdots+X_6=0\rangle$};

\draw[map,shorten <=5pt,shorten >=5pt] (TL.east) -- node[above,group] {$f_5$} (TR.west);
\draw[map,shorten <=10pt,shorten >=9pt] (TL.south) --
  node[left=3pt,group] {$i_2\circ i_1\circ i_4$} node[right=3pt,group] {$\cong$} (BL.north);
\draw[map,shorten <=10pt,shorten >=9pt] (TR.south) -- node[right=3pt,group] {$i$} (BR.north);
\draw[map,shorten <=5pt,shorten >=5pt] (BL.east) -- node[above,group] {$\partial_5$} (BR.west);
\node[group] at (5.45,2.38) {\Large$\circlearrowright$};

\node[element] (u)      at (3.2,3.98) {$u_2\otimes 1$};
\node[element] (diff)   at (7.5,3.98) {$\pm(X_6-X_5)$};
\node[element] (one)    at (3.2,.7)  {$1$};
\node[element] (XsA)    at (11.05,3.98) {$X_1,X_2,X_3$};
\node[element] (XsB)    at (13.05,3.98) {$X_4,X_5$};
\node[element] (A)      at (11.05,0) {$A$};
\node[element] (B)      at (13.05,0) {$B$};
\node[element] (source) at (2.5,-.77) {$1$};
\node[element] (image)  at (8.9,-.77) {$\mp 3(A+B)$};

\draw[element map] (u.east)      -- (diff.west);
\draw[element map] (u.south)     -- (one.north);
\draw[element map] (XsA.south)   -- (A.north);
\draw[element map] (XsB.south)   -- (B.north);
\draw[element map] (source.east) -- (image.west);
\end{tikzpicture}
\end{center}

By commutativity of this diagram, we see that the generator of $\Kh^{-2,-4}(\khword{xxx0})$ gets mapped to 
\begin{align*}
 \partial_5(1)=\pm i(X_6-X_5)=\pm\bigl((-3A-2B)-B\bigr)=\mp3(A+B).
\end{align*}
By exactness, $\ker(i_5)=\im(\partial_5)=\langle 3(A+B)\rangle$. This subgroup lies in $\im(i)$, so it is also the kernel of the restriction of $i_5$ to $\im(i)$. Since $A$ and $A+B$ form a basis of $\im(i)$, we obtain
\begin{align*}
 \im(i_5\circ i)\cong\frac{\im(i)}{\langle 3(A+B)\rangle}
 \cong \Z\oplus\Z_3
 \quad\text{inside }\Kh^{0,0}(B_3).
\end{align*}
In particular, $i_5(A+B)$ has order exactly three as claimed. 

\subsection{Further notation}

We now introduce some additional notation for the general case.

\subsubsection{Partial resolutions}
Let $S$ and $T$ be disjoint subsets of
\begin{equation*}
 \{1,\ldots,2n-1\}\setminus\{n\}.
\end{equation*}
We denote by $D_{S,T}$ the diagram obtained by taking the turnback resolution at each position in $S$, leaving the crossings at the positions in $T$ unresolved, and taking the straight resolution at all remaining positions after the full-twist.

We write $D_S=D_{S,\varnothing}$ for the corresponding complete resolution. In particular, $D_\varnothing=K_n$. For every complete resolution $D_S$, we choose alternating orientations at the entrance to the full-twist, starting with the first strand oriented along the braid. For $D=D_{S,T}$ and $e\in T$, we have
\begin{equation*}
 D_0=D_{S\cup\{e\},T\setminus\{e\}},\qquad D_1=D_{S,T\setminus\{e\}}.
\end{equation*}

For example, in the notation of Section~\ref{sec:case-three}, we have $\khword{xxx0}=D_{\{5\},\{1,2,4\}}$ and $\khword{xxx1}=D_{\varnothing,\{1,2,4\}}$.

\subsubsection{Gradings}
Let $t=|S|$ and $\ell=2n-2-|S|-|T|$ denote the numbers of turnback and straight resolutions in $D=D_{S,T}$, respectively. For the bidegree on $D$ corresponding to bidegree $(0,0)$ on $B_n$, we write
\begin{equation*}
 h_D=\frac{w(D)-2-\ell+t}{2},\qquad q_D=3h_D+\ell-t.
\end{equation*}
In particular, for a complete resolution $D_S$, we have $(h_{D_S},q_{D_S})=(t,2n-2+t)$, as we will verify in Lemma~\ref{lem:shifts}.

\subsubsection{State inclusions}
The inclusion of the subcomplex consisting of states that are straight at every position in $T$ induces a map
\begin{equation*}
 \iota_D\colon\Kh^{t,2n-2+t}(D_S)\longrightarrow\Kh^{h_D,q_D}(D).
\end{equation*}
Equivalently, $\iota_D$ is the composition of the maps $i_e$ obtained by restoring all crossings in $T$. For $S=\varnothing$, we call the image of $\iota_D$ the \emph{full-twist image}. In the example of Section~\ref{sec:case-three}, we have
\begin{equation*}
 \iota_{\khword{xxx1}}=i,\qquad \iota_{B_3}=i_5\circ i.
\end{equation*}

\subsection{Writhes, grading shifts, and complete resolutions}\label{sec:restore}

In this section, we compute the grading shifts for partial resolutions and identify the links represented by complete resolutions.

\begin{lem}\label{lem:writhes}
Let $\epsilon_i=1$ if the strand $i$ is oriented in the braid direction in the full-twist and $\epsilon_i=-1$ otherwise. Then the writhe of $D=D_{S,T}$ computes as
\begin{align*}
 w(D)=2n-\Bigl(\sum_{i=1}^{2n}\epsilon_i\Bigr)^2-|T|.
\end{align*}
In particular, we have $w(B_n)=2$ and $w(D_S)=2n$ for every complete resolution $D_S$.
\end{lem}

\begin{proof}
In the full-twist, the strands $i,j$ cross twice and contribute $-2\epsilon_i\epsilon_j$ to the writhe. Summing over pairs gives $2n-(\sum_i\epsilon_i)^2$. All unresolved crossings after the full-twist are negative, and thus each contributes $-1$ to the writhe.
\end{proof}

\begin{lem}\label{lem:shifts}
For a complete resolution $D_S$ with $t=|S|$, we have $(h_{D_S},q_{D_S})=(t,2n-2+t)$. For a partial resolution $D=D_{S,T}$, any $e\in T$ and any integer $k$, the following sequence is exact
\begin{equation}\label{eq:restore}
\Kh^{h_{D_0}+k-1,q_{D_0}}(D_0)\xrightarrow{\partial_e} \Kh^{h_{D_1}+k,q_{D_1}}(D_1)\xrightarrow{i_e} \Kh^{h_D+k,q_D}(D)\longrightarrow \Kh^{h_{D_0}+k,q_{D_0}}(D_0).
\end{equation}
\end{lem}

\begin{proof}
For a complete resolution $D_S$, we have $w(D_S)=2n$ by Lemma~\ref{lem:writhes} and $\ell=2n-2-t$. Thus,
\begin{align*}
 h_{D_S}&=\frac{2n-2-(2n-2-t)+t}{2}=t,\\
 q_{D_S}&=3t+2n-2-2t=2n-2+t.
\end{align*}
Now let $D=D_{S,T}$ and $e\in T$. Since the crossing at position $e$ is negative, we choose orientations on $D_0$ and $D_1$ as in Lemma~\ref{lem:negative}.

For $D_1$, we have $w(D_1)=w(D)+1$ and the number of straight resolutions increases by one. Hence,
\begin{align*}
 h_{D_1}&=\frac{w(D)+1-2-(\ell+1)+t}{2}=h_D,\\
 q_{D_1}&=3h_D+\ell+1-t=q_D+1.
\end{align*}
For $D_0$, the number of turnback resolutions increases by one. Writing $\alpha=(w(D_0)-w(D)+1)/2$, we obtain
\begin{align*}
 h_{D_0}&=\frac{w(D_0)-2-\ell+t+1}{2}=h_D+\alpha,\\
 q_{D_0}&=3(h_D+\alpha)+\ell-t-1=q_D+3\alpha-1.
\end{align*}
Applying Viro's long exact sequence from Lemma~\ref{lem:negative} in bidegree $(h_D+k,q_D)$ and substituting the above identities yields the claimed exact sequence.

Finally, reorienting components shifts both the Khovanov gradings and the assigned bidegrees by $(\Delta w/2,3\Delta w/2)$. Thus, the sequence also holds for our chosen orientations.
\end{proof}

For a complete resolution $D_S$, we partition the $2n$ strands into intervals of consecutive strands by declaring that strands $e$ and $e+1$ belong to the same interval if and only if $e\in S$. In particular, strands $n$ and $n+1$ always belong to different intervals.

We call an interval \emph{odd} or \emph{even} according to the number of strands it contains. Since the total number of strands is even, the number of odd intervals is also even. We denote the number of odd intervals by $2a$ and the number of even intervals by $b$. Starting with $2n$ singleton intervals, each of the $t=|S|$ turnback resolutions joins two intervals. Thus,
\begin{equation*}
 2a+b=2n-t.
\end{equation*}

\begin{figure}[htbp]
\centering
\includegraphics[width=.61\linewidth]{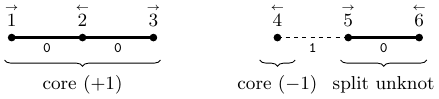}
\caption{The resolution $\khword{0010}$ of $B_3$. Solid lines indicate turnback resolutions and the dashed line indicates a straight resolution. The braces indicate the three intervals of consecutive strands. The two odd intervals give oppositely oriented core circles, and the even interval gives a split unknot.}
\label{fig:intervals}
\end{figure}

For example, for the resolution $\khword{0010}$ of $B_3$, we have $S=\{1,2,5\}$ and obtain the three intervals
\begin{equation*}
 \{1,2,3\},\qquad \{4\},\qquad \{5,6\},
\end{equation*}
as illustrated in Figure~\ref{fig:intervals}. In this case, we have $a=b=1$.

\begin{lem}\label{lem:types}
Let $D_S$ be a complete resolution with $2a$ odd intervals and $b$ even intervals. Then
\begin{equation*}
 D_S\simeq K_a\sqcup U_b.
\end{equation*}
\end{lem}

\begin{proof}
Before inserting the full-twist, we draw the $2n$ strands as concentric circles in an annulus. The $t$ turnback bands join successive circles, leaving $2n-t$ embedded circles, one per interval. The winding number of each circle is the sum of the alternating signs on its interval. An even interval thus gives a circle bounding a disk, and an odd interval gives a core circle oriented according to its first strand. The core orientations alternate since each odd interval reverses the starting sign of the next interval and each even interval preserves it. We insert the full-twist by twisting the annulus once. Each disk still lies in the annulus, so we can split off the unknots in small balls around these disks, starting with an innermost disk. This leaves one full-twist on the $2a$ core circles.
\end{proof}

A single turnback gives $K_{n-1}\sqcup U_1$. Two adjacent turnbacks give an interval of length three and hence $K_{n-1}$. Two disjoint turnbacks give two intervals of length two and hence $K_{n-2}\sqcup U_2$.

Returning to the example in Figure~\ref{fig:intervals}, the intervals $\{1,2,3\}$ and $\{4\}$ give two oppositely oriented core circles, while the interval $\{5,6\}$ gives a split unknot. Thus,
\begin{equation*}
 D_{\{1,2,5\}}\simeq K_1\sqcup U_1.
\end{equation*}

\subsection{Khovanov homology and saddles on complete resolutions}

In this section, we compute the relevant parts of the Khovanov homology of the complete resolutions and the saddle maps between them.

\begin{lem}\label{lem:complete}
Let $D_S\simeq K_a\sqcup U_b$ be a complete resolution with $t=|S|>0$. Then
\begin{equation*}
 \Kh^{t-1,2n-2+t}(D_S)\cong
 \begin{cases}
  \Z\langle u_a\otimes1^{\otimes b}\rangle & \text{if }t=1,\\[2mm]
  \Z\langle v_a\otimes1^{\otimes b}\rangle & \text{if }t=3\text{ and }a>0,\\[2mm]
  0 & \text{otherwise}.
 \end{cases}
\end{equation*}
Furthermore, $\Kh^{t,2n-2+t}(D_S)$ is free abelian.
\end{lem}

\begin{proof}
If $a=0$, then $t\geq2$ and both groups vanish since the Khovanov homology of an unlink is supported in homological degree zero.

Suppose that $a>0$. The relevant parts of the Khovanov homology of $K_a$ were computed in Lemmas~\ref{lem:center} and~\ref{lem:range}. We apply the Künneth formula of Lemma~\ref{lem:kunneth} to
\begin{equation*}
 D_S\simeq K_a\sqcup U_b.
\end{equation*}
Labelling $j$ many of the $b$ split unknots by $x$ and the remaining ones by $1$ leaves quantum degree
\begin{equation*}
 2n-2+t-b+2j=2a+2t-2+2j
\end{equation*}
on $K_a$, where we used that $2a+b=2n-t$. Then in homological degree $t$, Lemma~\ref{lem:range} immediately implies that all summands are free abelian. In homological degree $t-1$, the quantum degree on $K_a$ has to be
\begin{equation*}
 2a+2(t-1)+2j.
\end{equation*}
By Lemmas~\ref{lem:center} and~\ref{lem:range}, all summands with $j>0$ vanish. For $j=0$, the only nontrivial contributions occur when $t-1=0$ or $t-1=2$. In these cases, we obtain an infinite cyclic group generated by $u_a\otimes1^{\otimes b}$ or $v_a\otimes1^{\otimes b}$, respectively.
\end{proof}

For the next two lemmas, we extend the notation $f_i$ and $g_i$ from Section~\ref{sec:saddle-maps} to all pairs of adjacent strands of $K_a$, including strands $a$ and $a+1$.

\begin{lem}\label{lem:saddle}
For $a\ge2$, the saddle $f_i$ acts as
\begin{align*}
    f_i\colon\Kh^{0,2a-1}(K_{a-1}\sqcup U_1)&\longrightarrow\Kh^{0,2a-2}(K_a)\\
    u_{a-1}\otimes1 &\longmapsto \pm(X_{i+1}-X_i).
\end{align*}
\end{lem}

\begin{proof}
By Lemma~\ref{lem:range}, we have
\begin{equation*}
 g_i(u_a)=\pm u_{a-1}\otimes1.
\end{equation*}
The composition $f_i\circ g_i$ forms a tube between strands $i$ and $i+1$. Thus, by the neck-cutting relation~\cite[Section~11.2]{BN} and the definition of the strand classes in Lemma~\ref{lem:center}, we obtain
\begin{align*}
 f_i(u_{a-1}\otimes1)
 &=\pm f_i g_i(u_a)\\
 &=\pm\bigl(m_i(u_a\otimes x)+m_{i+1}(u_a\otimes x)\bigr)\\
 &=\pm(X_{i+1}-X_i). \qedhere
\end{align*}
\end{proof}

\subsection{Independence of saddle maps}
In this section, we study the saddle maps from complete resolutions with three turnbacks to complete resolutions with two turnbacks. We will show that the map induced by the sum of these saddle maps is injective. We will use this injectivity in the next section. Generalizing the notation introduced in Section~\ref{sec:twist}, we call
\begin{equation*}
 m_i(z\otimes x)\in\Kh^{h,q-2}(L)
\end{equation*}
the \emph{point class} of $z\in\Kh^{h,q}(L)$ at a chosen point on component $i$, where $m_i$ denotes the map induced by merging a small split unknot with $L$ at that point.

\begin{lem}\label{lem:indep}
Let $a\ge2$ and choose a point on each component of $K_a\sqcup U_b$. Denote the point classes of $v_a\otimes1^{\otimes b}$ by $b_1,\ldots,b_{2a+b}$. Then the map
\begin{equation*}
 \begin{aligned}
  \Z^{2a+b}&\longrightarrow\Kh^{2,2a+2+b}(K_a\sqcup U_b)\\
  e_i&\longmapsto b_i
 \end{aligned}
\end{equation*}
is injective and the torsion subgroup of its cokernel is either trivial or isomorphic to $\Z_2$.
\end{lem}

\begin{figure}[htb]
\centering
\includegraphics[width=.91\linewidth]{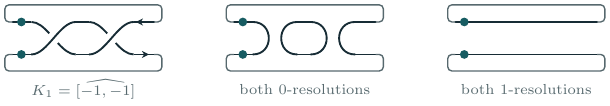}
\caption{The two chosen points on $K_1$ lie on the same circle in the all-zero resolution and on different circles in the all-one resolution. The two labellings $x\otimes1$ and $1\otimes x$ of the all-one resolution represent generators of $\Kh^{2,4}(K_1)\cong\Z$ that differ by~a~sign.}
\label{fig:hopf}
\end{figure}

\begin{proof}
By Lemmas~\ref{lem:kunneth} and~\ref{lem:range}, we have
\begin{equation*}
 \Phi\colon\Kh^{2,2a+2+b}(K_a\sqcup U_b)
 \cong\Kh^{2,2a+2}(K_a)\oplus\Z^b.
\end{equation*}
The first summand corresponds to labelling all split unknots by $1$. Labelling exactly one by $x$ leaves quantum degree $2a+4$ on $K_a$, so the $b$ point classes on the split unknots form a basis of the second summand. All other terms vanish by Lemma~\ref{lem:range}. Under this decomposition, the $\Phi$ is the direct sum of the corresponding map for $b=0$ and an isomorphism on $\Z^b$. Thus, it suffices to consider the case $b=0$ in which we will construct a homomorphism
\begin{equation*}
 P\colon\Kh^{2,2a+2}(K_a)\longrightarrow\Z^{2a}
\end{equation*}
such that $|\det(P\circ\Phi)|=2$.

Moving the chosen point on component $i$ past a crossing changes the sign of the corresponding point class $b_i$. Indeed, by the neck-cutting relation~\cite[Section~11.2]{BN}, the reverse saddle gives a null-homotopy of the sum of the two corresponding chain maps. Thus, up to changing the signs of the $b_i$, we may assume that all chosen points lie at a common slice immediately after the full-twist.

For $i=1,\ldots,2a-1$, we consider the composition
\begin{equation*}
 \begin{aligned}
 P_i\colon\Kh^{2,2a+2}(K_a)
 &\xrightarrow{g_i}\Kh^{2,2a+1}(K_{a-1}\sqcup U_1)\\
 &\xrightarrow{\pi_x}\Kh^{2,2a+2}(K_{a-1})\cong\Z,
 \end{aligned}
\end{equation*}
where $\pi_x$ denotes the projection onto the summand in which the split unknot is labelled $x$. By Lemma~\ref{lem:range}, we have $g_i(v_a)=\pm v_{a-1}\otimes1$. Since the saddle is disjoint from the chosen points, we may merge the small unknot labelled $x$ before or after applying $g_i$. After applying the saddle, the two chosen points on strands $i$ and $i+1$ lie on the same cap of the split unknot. Thus,
\begin{equation*}
 \begin{aligned}
 g_i(b_i)
 &=g_i\bigl(m_i(v_a\otimes x)\bigr)\\
 &=\pm v_{a-1}\otimes(1\cdot x)\\
 &=\pm v_{a-1}\otimes x.
 \end{aligned}
\end{equation*}
The same computation gives $g_i(b_{i+1})=g_i(b_i)$. For $j\notin\{i,i+1\}$, the split unknot retains its label $1$, and hence $\pi_x g_i(b_j)=0$. Choosing the sign of $P_i$ appropriately, we obtain
\begin{equation*}
 P_i(b_j)=
 \begin{cases}
  1 & \text{if }j=i,i+1,\\
  0 & \text{otherwise}.
 \end{cases}
\end{equation*}
To construct $P_{2a}$, we successively apply saddle moves to the pairs of strands
\begin{equation*}
 (3,4),\ldots,(2a-1,2a),
\end{equation*}
starting with the last pair. Each saddle reduces the number of strands in the full-twist by two and produces a split unknot. After these $a-1$ saddle moves, the remaining strands $1$ and $2$ form the Hopf link $K_1$ shown in Figure~\ref{fig:hopf}. Thus, we obtain the sequence
\begin{equation*}
 K_a\longrightarrow K_{a-1}\sqcup U_1
 \longrightarrow\cdots\longrightarrow K_1\sqcup U_{a-1}.
\end{equation*}
We denote the composition of the induced saddle maps by $G$. Since each saddle map has bidegree $(0,-1)$, the map $G$ has bidegree $(0,1-a)$. We define $P_{2a}$ to be the composition
\begin{equation*}
 \begin{aligned}
 P_{2a}\colon\Kh^{2,2a+2}(K_a)
 &\xrightarrow{G}\Kh^{2,a+3}(K_1\sqcup U_{a-1})\\
 &\xrightarrow{\pi_1}\Kh^{2,4}(K_1)\cong\Z,
 \end{aligned}
\end{equation*}
where $\pi_1$ denotes the projection onto the summand in which every split unknot is labelled $1$. Applying Lemma~\ref{lem:range} successively, we obtain
\begin{equation*}
 G(v_a)=\pm v_1\otimes1^{\otimes(a-1)}.
\end{equation*}
For $j\geq3$, the chosen point on strand $j$ lies on one of the resulting split unknots. Merging a small unknot labelled $x$ at this point changes its label from $1$ to $x$. Hence,
\begin{equation*}
 P_{2a}(b_j)=0\qquad\text{for }j\geq3.
\end{equation*}
In the all-one resolution of Figure~\ref{fig:hopf}, the first point puts $x$ on one of the two Hopf circles. This gives a generator of $\Kh^{2,4}(K_1)$, since the only relation in this degree is
\begin{equation*}
 [x\otimes1]+[1\otimes x]=0.
\end{equation*}
Furthermore, by the neck-cutting relation~\cite[Section~11.2]{BN}, we have
\begin{equation*}
 b_1+b_2=\pm f_1g_1(v_a).
\end{equation*}
Since the remaining saddle bands are disjoint from the first, we may cap the other pairs before applying $f_1$. With all pairs capped, the class lies in
\begin{equation*}
 \Kh^{2,a+4}(U_a)=0.
\end{equation*}
Hence $P_{2a}(b_1+b_2)=0$. Choosing the sign of $P_{2a}$ appropriately, we obtain
\begin{equation*}
 P_{2a}(b_j)=
 \begin{cases}
  1 & \text{if }j=1,\\
  -1 & \text{if }j=2,\\
  0 & \text{otherwise}.
 \end{cases}
\end{equation*}
Setting $P=(P_1,\ldots,P_{2a})$, the composition $P\circ\Phi$ is represented by the matrix
\begin{equation*}
 \begin{pmatrix}
  1&1&0&\cdots&0\\
  0&1&1&\cdots&0\\
  \vdots&&\ddots&\ddots&\vdots\\
  0&\cdots&0&1&1\\
  1&-1&0&\cdots&0
 \end{pmatrix},
\end{equation*}
whose determinant is straightforward to compute to have absolute value two. It follows that $\Phi$ is injective. Since $\Kh^{2,2a+2}(K_a)$ is free abelian by Lemma~\ref{lem:range}, the product of the invariant factors of $\Phi$ divides $|\det(P\circ\Phi)|=2$. Thus, the torsion subgroup of its cokernel has order at most two.
\end{proof}

\begin{lem}\label{lem:double}
Let $S$ and $T$ be disjoint sets of braid positions with $|S|=2$. For each $e\in T$, let $f_e$ denote the saddle map from $D_{S\cup\{e\}}$ to $D_S$. Then the map
\begin{align*}
 \bigoplus_{e\in T}\Kh^{2,2n+1}(D_{S\cup\{e\}}) \xrightarrow{\ \sum_{e\in T} f_e\ }\Kh^{2,2n}(D_S)
\end{align*}
is injective and the torsion subgroup of its cokernel is either trivial or isomorphic to $\Z_2$.
\end{lem}

\begin{proof}
Write $F=\sum_{e\in T}f_e$. By Lemma~\ref{lem:complete}, both groups are free abelian and the domain of $F$ has rank at most $|T|$. If $n=2$, then $T=\varnothing$ and the claim follows immediately.

Suppose that $n\geq3$. By Lemma~\ref{lem:types}, we have $D_S\simeq K_a\sqcup U_b$ with $2a+b=2n-2$. Since two turnbacks give at most two even intervals, we have $a\geq n-2\geq1$. Thus Lemma~\ref{lem:center} implies that $\Kh^{2,2n+2}(D_S)\cong\Z$ is generated by $v_a\otimes1^{\otimes b}$.
For each $e\in T$, we apply the reverse saddle $g_e$ and then $f_e$ to $v_a\otimes1^{\otimes b}\in\Kh^{2,2n+2}(D_S)$ which gives a class
\begin{equation*}
 w_e=f_eg_e(v_a\otimes1^{\otimes b})\in\Kh^{2,2n}(D_S).
\end{equation*}
We order the intervals $I_1,\ldots,I_{2n-2}$ of $D_S$ by increasing strand number and denote by $b_i$ the point class of $v_a\otimes1^{\otimes b}$ on the component corresponding to $I_i$. Since $e\notin S$ for $e\in T$, strand $e$ is the last strand of an interval $I_{i(e)}$. By the proof of Lemma~\ref{lem:types}, $g_e$ merges the components corresponding to $I_{i(e)}$ and $I_{i(e)+1}$. Thus, the neck-cutting relation~\cite[Section~11.2]{BN} gives
\begin{equation*}
 w_e=\pm b_{i(e)}\pm b_{i(e)+1},
\end{equation*}
where the signs account for moving the points to the chosen arcs.

Suppose first that $a\geq2$. By Lemma~\ref{lem:indep}, the point classes $b_1,\ldots,b_{2n-2}$ are linearly independent. Replacing $b_{i(e)}$ by $w_e$ for each $e\in T$ gives another basis of the subgroup generated by the point classes. Indeed, since the indices $i(e)$ are pairwise distinct, the change of basis matrix is triangular with diagonal entries $\pm1$. Thus the natural projection
\begin{equation*}
 \Kh^{2,2n}(D_S)/\langle w_e\mid e\in T\rangle
 \longrightarrow \Kh^{2,2n}(D_S)/\langle b_1,\ldots,b_{2n-2}\rangle
\end{equation*}
has free abelian kernel and is therefore injective on torsion. By Lemma~\ref{lem:indep}, the torsion subgroup of the group on the left has order at most two.

If $a=1$, then $n=3$ and $D_S\simeq K_1\sqcup U_2$. There is one turnback in each block of three strands, so the two remaining braid positions involve different split unknots. Projecting onto the two summands with labels $(x,1)$ and $(1,x)$ sends each $w_e$ to $\pm v_1$ in the corresponding summand and to zero in the other. Hence the classes $w_e$, $e\in T$, form a basis of a direct summand of $\Kh^{2,2n}(D_S)$.

In both cases, the classes $w_e$ generate a subgroup of $\im F$ of rank $|T|$. Since the domain of $F$ is free abelian of rank at most $|T|$, the map $F$ is injective and this subgroup has finite index in $\im F$. Thus the cokernel of $F$ is obtained from $\Kh^{2,2n}(D_S)/\langle w_e\mid e\in T\rangle$ by quotienting out a finite subgroup. Since every finite subgroup of an abelian group is contained in its torsion subgroup, the torsion subgroup of $\operatorname{coker}F$ is either trivial or isomorphic to $\Z_2$, as claimed.
\end{proof}

\subsection{Maps induced by the inclusions of states}

In this section, we determine the kernel of the map $\iota_D$ induced by the inclusion of states.

\begin{lem}\label{lem:transport}
Let $D=D_{S,T}$ and $t=|S|$.
\begin{enumerate}[(i)]
\item If $t>0$, the inclusion of states straight at every position in $T$ induces a surjection
\begin{equation*}
 \Kh^{t-1,2n-2+t}(D_S)\longrightarrow\Kh^{h_D-1,q_D}(D).
\end{equation*}
\item For every $t\ge0$, we have
\begin{equation*}
 \ker\iota_D=\sum_{e\in T}\im f_e,
\end{equation*}
where $f_e\colon\Kh^{t,2n-1+t}(D_{S\cup\{e\}})\longrightarrow\Kh^{t,2n-2+t}(D_S)$ is the saddle map.
\end{enumerate}
\end{lem}

\begin{proof}
We prove both assertions simultaneously by induction on $|T|$. For $T=\varnothing$, both assertions are immediate. Otherwise, choose $e\in T$ and write $D_0,D_1$ for the two resolutions at $e$. The inclusion of the subcube of states straight at every position in $T\setminus\{e\}$ commutes with the short exact sequence at $e$. By naturality of~\eqref{eq:restore}, the following square commutes with compatible choices of signs.
\begin{equation*}
\begin{tikzcd}[column sep=large,row sep=large]
 \Kh^{t,2n-1+t}(D_{S\cup\{e\}}) \arrow[r,"f_e"] \arrow[d,"j_0"']
 & \Kh^{t,2n-2+t}(D_S) \arrow[d,"\iota_{D_1}"]\\
 \Kh^{h_{D_0}-1,q_{D_0}}(D_0) \arrow[r,"\partial_e"]
 & \Kh^{h_{D_1},q_{D_1}}(D_1)
\end{tikzcd}
\end{equation*}
Since $D_0$ has $t+1$ turnbacks, $j_0$ is surjective by~(i) for $D_0$. Thus, by exactness of~\eqref{eq:restore} and commutativity of the square,
\begin{equation*}
 \ker i_e=\im\partial_e=\im(\partial_e\circ j_0)=\iota_{D_1}(\im f_e).
\end{equation*}
As $\iota_D=i_e\circ\iota_{D_1}$, we obtain
\begin{equation*}
 \begin{aligned}
 \ker\iota_D
 &=\iota_{D_1}^{-1}(\ker i_e)\\
 &=\ker\iota_{D_1}+\im f_e\\
 &=\sum_{e'\in T}\im f_{e'},
 \end{aligned}
\end{equation*}
where the last equality follows from~(ii) for $D_1$. This proves~(ii).

For~(i), suppose that $t>0$. We first observe that the map
\begin{equation*}
 \bigoplus_{e'\in T}\Kh^{t,2n-1+t}(D_{S\cup\{e'\}})
 \xrightarrow{\ \sum_{e'\in T} f_{e'}\ }\Kh^{t,2n-2+t}(D_S)
\end{equation*}
is injective. For $t=2$, this follows from Lemma~\ref{lem:double}. For $t\ne2$, the domain vanishes by Lemma~\ref{lem:complete}, since $t+1$ is either two or at least four. In particular, $f_e$ is injective and, by~(ii) for $D_1$, we have
\begin{equation*}
 \im f_e\cap\ker\iota_{D_1}
 =\im f_e\cap\sum_{e'\in T\setminus\{e\}}\im f_{e'}
 =0.
\end{equation*}
Hence $\iota_{D_1}\circ f_e=\partial_e\circ j_0$ is injective. Since $j_0$ is surjective, $\partial_e$ is injective as well. By considering the rows of~\eqref{eq:restore} for $k=-1$ and $k=0$, we see that the map
\begin{equation*}
 \Kh^{h_{D_1}-1,q_{D_1}}(D_1)\longrightarrow\Kh^{h_D-1,q_D}(D)
\end{equation*}
is surjective. Composing with the surjection in~(i) for $D_1$ proves~(i) for $D$.
\end{proof}

\begin{lem}\label{lem:one-relation}
Let $D=D_{\varnothing,T}$. Then
\begin{equation*}
 \ker\iota_D=\langle X_{e+1}-X_e\mid e\in T\rangle.
\end{equation*}
In particular, restoring the crossing at position $e$ imposes precisely the relation $X_{e+1}=X_e$ on the full-twist image, independently of the order in which the crossings are restored.
\end{lem}

\begin{proof}
By Lemma~\ref{lem:transport}(ii), we have
\begin{equation*}
 \ker\iota_D=\sum_{e\in T}\im f_e.
\end{equation*}
For each $e\in T$, we have $D_{\{e\}}\simeq K_{n-1}\sqcup U_1$. By Lemma~\ref{lem:complete},
\begin{equation*}
 \Kh^{0,2n-1}(D_{\{e\}})=\Z\langle u_{n-1}\otimes1\rangle.
\end{equation*}
By Lemma~\ref{lem:saddle},
\begin{equation*}
 f_e(u_{n-1}\otimes1)=\pm(X_{e+1}-X_e).
\end{equation*}
Thus,
\begin{equation*}
 \ker\iota_D=\langle X_{e+1}-X_e\mid e\in T\rangle.
\end{equation*}
Since this subgroup depends only on $T$, the order in which the crossings are restored is irrelevant.
\end{proof}

\subsection{Constructing the torsion elements}

We now generalize the construction of the torsion element in Section~\ref{sec:case-three}. As in that example, we first restore all crossings except the last one.

\begin{proposition}\label{prop:torsion-class}
For every $n\ge2$, we have
\begin{equation*}
 \im\iota_{B_n}\cong\Z\oplus\Z_n.
\end{equation*}
In particular, the class $\iota_{B_n}(X_1+X_{n+1})$ has order $n$.
\end{proposition}

\begin{proof}
Let $D_1$ be the diagram obtained from $B_n$ by taking the straight resolution at position $2n-1$, and write
\begin{equation*}
 i=\iota_{D_1}\colon\Kh^{0,2n-2}(K_n)\longrightarrow\Kh^{0,1}(D_1).
\end{equation*}
By Lemma~\ref{lem:one-relation}, we have
\begin{align*}
 A&=i(X_1)=\cdots=i(X_n),\\
 B&=i(X_{n+1})=\cdots=i(X_{2n-1}).
\end{align*}
Together with the relation from Lemma~\ref{lem:center}, this gives
\begin{align*}
 \im i&=\langle A,B,i(X_{2n})\mid nA+(n-1)B+i(X_{2n})=0\rangle\\
 &\cong\Z\langle A\rangle\oplus\Z\langle B\rangle.
\end{align*}
By Lemma~\ref{lem:one-relation}, restoring the last crossing amounts to taking the quotient of $\im i$ by the subgroup generated by
\begin{align*}
 i(X_{2n}-X_{2n-1})&=-nA-(n-1)B-B\\
 &=-n(A+B).
\end{align*}
Since $A,A+B$ form a basis of $\im i$, this yields
\begin{equation*}
 \im\iota_{B_n}=\im(i_{2n-1}\circ i)
 \cong\frac{\im i}{\langle n(A+B)\rangle}
 \cong\Z\oplus\Z_n.
\end{equation*}
In particular, $i_{2n-1}(A+B)=\iota_{B_n}(X_1+X_{n+1})$ has order exactly $n$.
\end{proof}

\subsection{Getting direct summands}\label{sec:splitting}

For proving Theorem~\ref{thm:odd} it remains to show that $\iota_{B_n}(X_1+X_{n+1})$ generates a direct summand if $n$ is odd.

\begin{proof}[Proof of Theorem~\ref{thm:odd}]
Let $n\geq3$ be odd. By Proposition~\ref{prop:torsion-class}, the class
\begin{equation*}
 \iota_{B_n}(X_1+X_{n+1})\in\Kh^{0,0}(B_n)
\end{equation*}
has order $n$. To show that it generates a direct summand of $\Kh^{0,0}(B_n)$, it suffices to show that its image under the reduction map
\begin{equation*}
 \Kh^{0,0}(B_n)\longrightarrow\Kh^{0,0}(B_n;\Z_n)
\end{equation*}
still has order $n$. Indeed, $\Kh^{0,0}(B_n;\Z_n)$ is a finite abelian group annihilated by $n$. If the image of $\iota_{B_n}(X_1+X_{n+1})$ has order $n$, then for each prime power $p^e$ dividing $n$, it projects to a generator of some cyclic factor of order $p^e$ in the primary decomposition of this group. The reduction map followed by these projections restricts to an isomorphism from $\langle\iota_{B_n}(X_1+X_{n+1})\rangle$ onto the product of the chosen factors. Composing with the inverse of this restriction gives the desired retraction.

We now repeat the argument of Proposition~\ref{prop:torsion-class} with coefficients in $\Z_n$. To do so, we first verify that the results used in its proof remain valid over $\Z_n$. By the universal coefficient theorem, the natural map
\begin{equation*}
 \Kh^{h,q}(D)\otimes\Z_n\longrightarrow\Kh^{h,q}(D;\Z_n)
\end{equation*}
is injective and is an isomorphism whenever $\Kh^{h+1,q}(D)$ is free abelian. For a complete resolution $D_S$ with $t=|S|>0$, Lemma~\ref{lem:complete} therefore gives
\begin{equation*}
 \Kh^{t-1,2n-2+t}(D_S;\Z_n)
 \cong\Kh^{t-1,2n-2+t}(D_S)\otimes\Z_n.
\end{equation*}
Next, we show that the sum of saddle maps in Lemma~\ref{lem:double} remains injective over $\Z_n$. Denote the integral map by $F$. By Lemma~\ref{lem:double}, the torsion subgroup of its cokernel is either trivial or isomorphic to $\Z_2$. Since $n$ is odd, $F$ remains injective after tensoring with $\Z_n$. By the universal coefficient theorem, the natural maps
\begin{equation*}
 \Kh^{2,2n+1}(D_{S\cup\{e\}})\otimes\Z_n
 \longrightarrow\Kh^{2,2n+1}(D_{S\cup\{e\}};\Z_n)
\end{equation*}
are isomorphisms, whereas the natural map
\begin{equation*}
 \Kh^{2,2n}(D_S)\otimes\Z_n
 \longrightarrow\Kh^{2,2n}(D_S;\Z_n)
\end{equation*}
is injective. By naturality, the sum of the saddle maps with coefficients in $\Z_n$ is therefore injective as well. The proofs of Lemmas~\ref{lem:transport} and~\ref{lem:one-relation} now apply over $\Z_n$. In particular, restoring the crossing at position $e$ imposes precisely the relation $X_{e+1}=X_e$ on the strand classes.

By Lemma~\ref{lem:center} and the universal coefficient theorem, the only relation among the strand classes of $K_n$ over $\Z_n$ is
\begin{equation*}
 X_1+\cdots+X_{2n}=0.
\end{equation*}
As in Proposition~\ref{prop:torsion-class}, restoring all crossings identifies the strand classes within each of the two blocks of $n$ strands. Denoting their respective images by $A$ and $B$, we obtain
\begin{equation*}
 \langle A,B\rangle
 \cong\frac{\Z_n\langle A,B\rangle}{\langle n(A+B)\rangle}
 \cong\Z_n\oplus\Z_n,
\end{equation*}
since the relation $n(A+B)=0$ is automatic over $\Z_n$. Thus the reduction of $\iota_{B_n}(X_1+X_{n+1})$ corresponds to $(1,1)$ in $\Z_n\oplus\Z_n$ and has order $n$, as desired.
\end{proof}


\section{Prescribed groups in Khovanov homology}\label{sec:proof}

\begin{proof}[Proof of Theorem~\ref{thm:main}]
First, we prove the statement for $(h,q)=(0,0)$. By the classification of finitely generated abelian groups, we can write
\begin{equation*}
 G=\Z^b\oplus\bigoplus_{i=1}^t\Z_{p_i^{e_i}}
\end{equation*}
for some integers $b,t\geq0$, primes $p_i$ and positive integers $e_i$.

For each prime power $p^e$, choose a link $L_{p^e}$ whose integral Khovanov homology contains $\Z_{p^e}$ as a direct summand in some bidegree. For odd $p$, we take $L_{p^e}=B_{p^e}$ by Theorem~\ref{thm:odd}. For $p=2$, Liu and Liu~\cite[Theorem~1.2]{LL} construct a knot $L_{2^e}$ with $\Kh^{6e,16e-1}(L_{2^e})\cong\Z_{2^e}$. By Lemma~\ref{lem:doublemirror}, the link $W_{p^e}=L_{p^e}\sqcup\overline{L_{p^e}}$ satisfies
\begin{equation*}
 \Kh^{0,0}(W_{p^e})\cong\Z\oplus\Z_{p^e}\oplus H
\end{equation*}
for some finitely generated abelian group $H$. We now define
\begin{equation*}
 L_{G,(0,0)}=U_{2b}\sqcup\bigsqcup_{i=1}^t W_{p_i^{e_i}}.
\end{equation*}
Since $\Kh^{0,0}(U_{2b})$ is free abelian of rank $\binom{2b}{b}\geq b+1$, the split K\"unneth sequence of Lemma~\ref{lem:kunneth} gives a direct summand of $\Kh^{0,0}(L_{G,(0,0)})$ of the form
\begin{equation*}
 \Z^{b+1}\otimes(\Z\oplus\Z_{p_1^{e_1}})\otimes\cdots\otimes(\Z\oplus\Z_{p_t^{e_t}}).
\end{equation*}
Expanding this tensor product gives $G$ as a direct summand in bidegree $(0,0)$.

For arbitrary $(h,q)$, we consider the figure-eight knot $K4a1$ which has Khovanov homology
\begin{align*}
\operatorname{Kh}^{1,1}(K4a1)\cong\operatorname{Kh}^{-1,-1}(K4a1)\cong\mathbb Z.
\end{align*}
We define
\begin{align*}
L_{G,(h,q)}=L_{G,(0,0)}\sqcup\left(\bigsqcup_{j=1}^{|h|}K4a1\right)
\sqcup U_{|q-h|}.
\end{align*}
The summand in bidegree $(1,1)$ for $h>0$ and $(-1,-1)$ for $h<0$ in each copy of $K4a1$ shifts the bidegree by $(h,h)$ and the split unknots shift the quantum grading as desired. Thus, $G$ is a direct summand of $\Kh^{h,q}(L_{G,(h,q)})$, as claimed. 
\end{proof}

\newcommand{\etalchar}[1]{$^{#1}$}
\providecommand{\bysame}{\leavevmode\hbox to3em{\hrulefill}\thinspace}
\providecommand{\MR}{\relax\ifhmode\unskip\space\fi MR }
\providecommand{\MRhref}[2]{%
  \href{http://www.ams.org/mathscinet-getitem?mr=#1}{#2}
}
\providecommand{\href}[2]{#2}

\end{document}